\documentclass[10pt]{amsart}
\usepackage{fullpage, url, amssymb, multirow}
\usepackage{tikz}

\newcommand{\QQ}{\mathbb{Q}}

\newcommand{\ZZ}{\mathbb{Z}}

\newtheorem{theorem}{Theorem}[section]

\newtheorem{lemma}[theorem]{Lemma}

\theoremstyle{definition}
\newtheorem{remark}[theorem]{Remark}

\DeclareMathOperator{\rank}{rank}

\DeclareMathOperator{\Trace}{Trace}

\begin{document}

\title{Determinant lower bounds for even rootless lattices}
\author{Kiran S. Kedlaya}
\date{version of December 21, 2026}
\thanks{This paper is a byproduct of work conducted at ICERM during the fall 2026 thematic semester \emph{Computations on K3 Surfaces and Related Varieties}, funded by NSF grant DMS-2424556.
The author was further supported by NSF (grant DMS-2401536) and UC San Diego (Stefan E. Warschawski professorship).}

\maketitle

\begin{abstract}
We prove a lower bound for the determinant of an even positive definite lattice of rank at most $23$ with no roots.
The strategy is to exclude individual genera using embeddings into Niemeier lattices and a linear programming argument.
\end{abstract}

\section{Introduction}

The purpose of this note is to provide a computer-assisted but \emph{transparent} (in the sense of Remark~\ref{rem:transparent}) classification theorem for even rootless definite lattices with small determinant. Such lattices occur frequently in the study of K3 surfaces and related varieties (see Remark~\ref{rem:K3}).

Before stating the theorem, we introduce some relevant notation and terminology.
Throughout, let $K$ be an even integral positive definite lattice of rank $k$ with discriminant group $A_K$, so that the order $\#A_K$ equals the determinant of the Gram matrix of $K$ with respect to any basis (a/k/a the \emph{determinant} or \emph{discriminant} of $K$).
For $k$ odd we have $\#A_K \equiv 0 \pmod{2}$, while for $k$ even we have $\#A_K \equiv 0,1 \pmod{4}$.

A \emph{root} of $K$ is an element of squared norm 2; if no such element exists, we say that $K$ is \emph{rootless}. Since $K$ is even, it is rootless if and only if its minimum (i.e., minimum nonzero squared norm) is at least 4.

\begin{theorem} \label{thm:rootless lattice discriminant}
Suppose that $K$ is rootless of rank $k$ with $1 \leq k \leq 23$. 
\begin{enumerate}
\item[(a)]
We have $\#A_K \geq \delta_k$ for the value of $\delta_k$ listed in Table~\ref{table:packing-new}.

\item[(b)]
If $\#A_K > \delta_k$, then $\#A_K \geq \delta'_k$ for the value of $\delta'_k$ listed in Table~\ref{table:packing-new}.
\end{enumerate}
\end{theorem}
\begin{table}[ht]
\caption{Lower bounds for determinants of even rootless positive definite lattices
(Theorem~\ref{thm:rootless lattice discriminant}).}
\label{table:packing-new}
\begin{tabular}{c|cccccccccccc}
$k$ & 1 & 2 & 3 & 4 & 5 & 6 & 7 & 8 & 9 & 10 & 11 & 12 \\
\hline
$\delta_k$ & 4 & 12 & 32 & 64 & 128 & 192 & 256 & 256 & 512 & 768 & 972 & 729  \\
$\delta'_k$ & 6 & 15 & 36 & 80 & 160 & 243 & 384 & 512 & 768 & 960 & 1024 & 1024  \\
\end{tabular}

\begin{tabular}{c|cccccccccccc}
$k$ & 13 & 14 & 15 & 16 & 17 & 18 & 19 & 20 & 21 & 22 & 23\\
\hline
$\delta_k$ & 972 & 768 & 512 & 256 & 256 & 192 & 128 & 64 & 32 & 12 & 4 \\
$\delta'_k$ & 1024 & 960 & 768 & 512 & 384 & 243 & 160 & 80 & 36 & 15 & 6\\

\end{tabular}
\end{table}

\begin{remark} \label{rem:optimal entries}
Both parts of Theorem~\ref{thm:rootless lattice discriminant} are best possible. The entries of \cite[Table~6.4, third column]{conway-sloane} witness the optimality of (a); they are the smallest known examples of determinants of integral lattices with minimum at least 4, but Theorem~\ref{thm:rootless lattice discriminant} does \emph{not} say anything about this stronger property.

The structure of these examples explains the visible symmetry between $k$ and $24-k$ in Table~\ref{table:packing-new}: they all admit primitive embeddings into the Leech lattice (the unique even unimodular positive definite rootless lattice of rank 24), so their complements are also even rootless lattices of the same determinant.
\end{remark}

\begin{remark} \label{rem:K3}
Let $L$ be the Picard lattice of a K3 surface over a field (for the intersection pairing), let $v \in L$ be an ample class, and let $K$ be the orthogonal complement of the span of $v$ equipped with the negative of the induced pairing.
Then $K$ is even integral ($L$ is even integral by the Riemann--Roch theorem), positive definite (by the Hodge index theorem), and rootless (every root represents an effective class after a possible change of sign, and hence has nonzero pairing with $v$).
Consequently, Theorem~\ref{thm:rootless lattice discriminant} can be used to prove nonexistence results about K3 surfaces with specified properties. Indeed, its proof is built directly on ideas from \cite{pointless}, where it is shown there are no K3 surfaces over a finite field of order greater than 11 with no rational points.
\end{remark}

\begin{remark} \label{rem:strongly perfect}
Building on Remark~\ref{rem:optimal entries}, note that 
Theorem~\ref{thm:rootless lattice discriminant} says nothing about the conjecture that the lattices listed in \cite[Table~6.4, third column]{conway-sloane} give optimal lattice sphere packings in all dimensions up to 23.
However, that conjecture is known for $k \leq 9$ thanks to the computational classification 
of strongly perfect lattices of rank $k$ using Voronoi's algorithm:
see \cite{dutour-sikiric} for the case $k=9$ and references therein for the cases $1 \leq k \leq 8$.
This means in particular that part (a) of Theorem~\ref{thm:rootless lattice discriminant} was already known for $k \leq 9$; it may be possible to derive part (b) for $k \leq 9$ from the result of Voronoi's algorithm, but we did not attempt this.
\end{remark}

\begin{remark} \label{rem:LMFDB}
A natural approach to proving Theorem~\ref{thm:rootless lattice discriminant} would be to first enumerate genera of definite lattices of the relevant determinants, then enumerate the lattices in each genus. The first step is computationally easy (e.g., using the recipe described in \cite{conway-sloane}) and can definitely be carried out all the way up to rank 23.
The second step is significantly harder and it is unclear how far it can be pushed; however, if this can be achieved even with AI assistance, it would still meet our transparency benchmarks since the answers can be deterministically verified (Remark~\ref{rem:transparent}).
A partial answer to this question will be provided by a pending update to LMFDB \cite{lmfdb} which should include additional data on low-rank lattices (but this paper has no logical dependence on that data).

Except for small $k$ (namely, $k \leq 7$ plus a few cases with $k=8$), our proof works somewhat differently: we do enumerate genera in all ranks, but we avoid enumerating lattices within a particular genus.
Instead, we exploit the existence of primitive embeddings into a Niemeier lattice  (Lemma~\ref{lem:nikulin}) to give a nonexistence criterion in terms of a certain lattice of complementary rank $24-k$, which covers one whole genus at a time. 
This criterion (Lemma~\ref{lem:niemeier criterion3})
is a mild generalization of \cite[Lemma~7.4]{pointless}.

The fact that our strategy proceeds mostly genus-by-genus means that somewhat paradoxically, it is easier than direct enumeration even for $k = 8,9,10,11$, where the certificate lattices have to be of strictly larger rank than the lattices we are trying to classify!
\end{remark}

\begin{remark}
In subsequent work we plan to extend Theorem~\ref{thm:rootless lattice discriminant},
starting with identifying the even rootless lattices $K$ with $\#A_K = \delta_k$.
It should also be possible to determine, for each $k \in \{1,\dots,23\}$, the exact set of values which occur as the determinant of an even rootless lattice of rank $k$; it is not immediately obvious whether to expect the symmetry between $k$ and $24-k$ (Remark~\ref{rem:optimal entries}) to persist. 

A much harder version of this question would be to determine, for each $k \in \{1,\dots,23\}$, the exact set of values which occur as the determinant of a genus of even definite lattices containing no rootless lattice. One can give an effective upper bound using mass formulas (using GRH for $k=2$) but this is likely to be impractically large.
\end{remark}

\section{A criterion for excluding rootless lattices}

The key ingredient in our result is the following relaxation of \cite[Lemma~7.4]{pointless},
which gives a criterion for showing that there are no rootless lattices in a particular genus.
We relax the conditions in order to cover more genera.

\begin{lemma} \label{lem:nikulin}
For any positive integer $m$ divisible by $8$,
there exists a primitive embedding of $K$ into some even unimodular positive definite lattice of rank $m$ if and only if there exists an even negative definite form of rank $m-\rank(K)$ with discriminant form $A_K$.
\end{lemma}
\begin{proof}
See \cite[Theorem~1.12.2]{nikulin}.
\end{proof}

\begin{lemma} \label{lem:niemeier criterion3}
Assume that $K$ is not rootless.
Let $M$ be the Gram matrix of $K$ with respect to some basis $e_1,\dots,e_k$.
For each $r \in K$, 
define the column vector 
\begin{equation} \label{eq:vr}
\mathbf{v}_r := (\langle e_1, r \rangle_{K}, \dots, \langle e_k, r\rangle_{K}) \in \ZZ^k.
\end{equation}
Let $S$ be the (finite) set of nonzero vectors $\mathbf{v} \in \ZZ^k$ such that:
\begin{itemize}
\item[(i)] $M^{-1} \mathbf{v} \notin \ZZ^k$:
\item[(ii)] $\mathbf{v}^T M^{-1} \mathbf{v} \leq 2 - \frac{4}{n_{\mathbf{v}}^2}$
where $n_{\mathbf{v}} > 1$ is the smallest positive integer with $n_{\mathbf{v}} M^{-1} \mathbf{v} \in \ZZ^k$. 
\end{itemize}
Suppose that there exists a symmetric $k \times k$ real matrix $T$ such that
$\Trace(T M) \leq 24$ and
\begin{equation} \label{eq:niemeier3}
\sum_{r \in R_K} (2 - \mathbf{v}_r^T T \mathbf{v}_r) + \sum_{\mathbf{v} \in S} \left\lfloor \frac{2}{\mathbf{v}^T M^{-1} \mathbf{v}} \right\rfloor \max\{0, 2 - \mathbf{v}^T T \mathbf{v}\}  < 4(24- \Trace(TM)).
\end{equation}
Then there exists no primitive embedding of any lattice in the same genus as $K$ into a Niemeier lattice with rootless orthogonal complement.
\end{lemma}
\begin{proof}
Suppose by way of contradiction that $K' \hookrightarrow N'$ is a primitive embedding into a Niemeier lattice $N'$ with rootless orthogonal complement $L$. By \cite[Proposition~1.6.1]{nikulin}, this embedding corresponds to an anti-isomorphism $A_{K'} \cong A_L$ of finite quadratic spaces; since the discriminant group is a genus invariant, we can apply Lemma~\ref{lem:nikulin} to obtain a primitive embedding $K \hookrightarrow N$ into another Niemeier lattice $N$ with orthogonal complement $L$.

Since $K$ has a root, $N$ cannot be the Leech lattice.
Writing $R_N$ for the root system of $N$, Venkov's identity
\cite[Chapter~18, Proposition~1]{conway-sloane}
states that
\begin{equation} \label{eq:Niemeier-Venkov}
\sum_{r \in R_N} \langle r, v \rangle_N^2 = 2h \langle v,v \rangle_N \qquad \mbox{for all $v \in N$}
\end{equation}
where $h \geq 2$ is the Coxeter number of $R_N$ (meaning the common Coxeter number of all components of $R_N$).
From \eqref{eq:Niemeier-Venkov}, we formally deduce the bilinear analogue
\begin{equation} \label{eq:Niemeier-Venkov1}
\sum_{r \in R_N} \langle r, v \rangle_N\langle r, w \rangle_N = 2h \langle v,w \rangle_N \qquad \mbox{for all $v,w \in N$}.
\end{equation}
We extend the definition of $\mathbf{v}_r$ in \eqref{eq:vr} to $r \in R_N$ by setting
\begin{equation} \label{eq:vr1}
\mathbf{v}_r := (\langle e_1, r \rangle_{N}, \dots, \langle e_k, r\rangle_{N}) \in \ZZ^k.
\end{equation}
Specializing \eqref{eq:Niemeier-Venkov1} to the rows of $M$, we deduce that
\begin{equation}
\sum_{r \in R_N} \mathbf{v}_r \mathbf{v}_r^T = 2h M.
\end{equation}
Multiplying by $T$ on both sides, taking the trace, remembering that $\Trace(AB) = \Trace(BA)$,
and identifying the $1 \times 1$ matrix  $\mathbf{v}_r^T T \mathbf{v}_r$ with its trace yields
\begin{equation} \label{eq:trace from venkov}
\sum_{r \in R_N} \mathbf{v}_r^T T \mathbf{v}_r = \sum_{r \in R_N} \Trace(\mathbf{v}_r^T T \mathbf{v}_r) = 2h \Trace(TM).
\end{equation}
To rewrite this in a more useful form, we first check that $\mathbf{v}_r \in S$ for all $r \in R_N \setminus R_K$:
\begin{itemize}
\item
$\mathbf{v}_r$ is nonzero because $L$ is rootless;
\item
the projection $r'$ of $r$ to $K \otimes \QQ$ satisfies $\mathbf{v}_r^T M^{-1} \mathbf{v}_r = \langle r', r' \rangle_K \leq \langle r, r \rangle_N = 2$;
\item
for $n$ the smallest integer for which $n M^{-1} \mathbf{v}_r\in \ZZ^k$,
$n(r-r')$ is a nonzero element of $L$ and so 
\[
2n^2 - n^2 \mathbf{v}_r^T M^{-1} \mathbf{v}_r = \langle nr, nr \rangle_N - \langle nr', nr' \rangle_K \geq \langle n(r-r'), n(r-r')\rangle_L \geq 4.
\]
\end{itemize}
For $\mathbf{v} \in S$, let $m_{\mathbf{v}}$ be the number of  $r \in R_N \setminus R_K$ with $\mathbf{v}_r = \mathbf{v}$. From \eqref{eq:trace from venkov}, we now obtain
\begin{align} \label{eq:niemeier sum1}
2h (24 - \Trace(TM)) &= \sum_{r \in R_K} (2 - \mathbf{v}_r^T T \mathbf{v}_r) + \sum_{r \in R_N \setminus R_K} (2 - \mathbf{v}_r^T T \mathbf{v}_r) \\
\nonumber &= \sum_{r \in R_K} (2 - \mathbf{v}_r^T T \mathbf{v}_r) + \sum_{\mathbf{v} \in S} m_{\mathbf{v}} (2 - \mathbf{v}^T T \mathbf{v}).
\end{align}
Let $r_1,\dots,r_m$ be the elements of $R_N \setminus R_K$ with $\mathbf{v}_{r_i} = \mathbf{v}$.
As these elements share a common projection to $K \otimes \QQ$,
 their projections $r''_1,\dots,r''_m$ to $L\otimes \QQ$ satisfy $r''_i - r''_j = r_i - r_j \in N \cap (L \otimes \QQ) = L$.
We thus have
\begin{align*}
0 &\leq \left\langle \sum_{i=1}^m r''_i, \sum_{i=1}^m r''_i \right\rangle_N = \sum_{i=1}^m \langle r''_i, r''_i \rangle_N + \sum_{1 \leq i < j \leq m} 2\langle r''_i, r''_j \rangle_N \\
&= m \sum_{i=1}^m \langle r''_i, r''_i \rangle_N - \sum_{1 \leq i < j \leq m} \langle r''_i-r''_j, r''_i - r''_j \rangle_N \\
&\leq m^2(2 - \mathbf{v}^T M^{-1} \mathbf{v}) - \frac{m (m-1)}{2} (4)
 = m(2 - m \mathbf{v}^T M^{-1} \mathbf{v}).
\end{align*}
This yields
$m_{\mathbf{v}} \leq \left\lfloor \frac{2}{\mathbf{v}^T M^{-1} \mathbf{v}} \right\rfloor$;
combining with \eqref{eq:niemeier sum1} yields
\begin{align}
2h (24 - \Trace(TM)) &= \sum_{r \in R_K} (2 - \mathbf{v}_r^T T \mathbf{v}_r) + \sum_{\mathbf{v} \in S} m_{\mathbf{v}} (2 - \mathbf{v}^T T \mathbf{v}) \\
\nonumber &\leq \sum_{r \in R_K} (2 - \mathbf{v}_r^T T \mathbf{v}_r) + \sum_{\mathbf{v} \in S} m_{\mathbf{v}} \max\{0, 2 - \mathbf{v}^T T \mathbf{v}\} \\
\nonumber &\leq \sum_{r \in R_K} (2 - \mathbf{v}_r^T T \mathbf{v}_r) + \sum_{\mathbf{v} \in S} \left\lfloor \frac{2}{\mathbf{v}^T M^{-1} \mathbf{v}} \right\rfloor \max\{0, 2 - \mathbf{v}^T T \mathbf{v}\}.
\end{align}
Since $h \geq 2$ and $\Trace(TM) \leq 24$, this contradicts \eqref{eq:niemeier3}.
\end{proof}

\begin{remark} \label{rem:niemeier criterion}
In Lemma~\ref{lem:niemeier criterion3}, the conditions on $T$ can be enforced by checking the following conditions:
\begin{enumerate}
    \item[(a)] we have  $\mathbf{v}_r^T T \mathbf{v}_r \geq 2$ for every $r \in R_K$ and $\mathbf{v}^T T \mathbf{v} \geq 2$ for every $\mathbf{v} \in S$;
    \item[(b)] $\Trace(T M) \leq 24$; and
    \item[(c)] if $\Trace(T M) = 24$, then there exists a root $r$ of $K$ such that $\mathbf{v}_r^T T \mathbf{v}_r > 2$.
\end{enumerate}
Condition (a) can in turn be enforced by assuming that $T$ is a symmetric positive definite \emph{integer} matrix with even diagonal entries, as then $\mathbf{v}^T T \mathbf{v} \geq 2$ for every  nonzero $\mathbf{v} \in \ZZ^k$; this recovers \cite[Lemma~7.4]{pointless}.
\end{remark}

\begin{remark} \label{rem:rootless certificate}
In Lemma~\ref{lem:niemeier criterion3}, if we allow $K$ to be rootless but retain the conditions on $T$, then we can still conclude that there exists no primitive embedding of $K$ itself into a \emph{rootful} Niemeier lattice with rootless orthogonal complement.
That is, if there does exist a rootless lattice $L$ in the complementary genus,
then $K$ and $L$ glue to the Leech lattice; in particular, we can classify $L$ by computing the orbit of embeddings of $K$ into the Leech lattice under the automorphism group of the latter
(i.e., the Conway group $\mathrm{Co}_0$).
\end{remark}

\section{Applying the criterion}

\begin{lemma} \label{L:initial bound}
If $K$ is rootless of rank $k$ with $1 \leq k \leq 23$,
then $\#A_K \geq \delta_{k,0}$ for $\delta_{k,0}$ as in Table~\ref{table:packing-old}.
\end{lemma}
\begin{proof}
See \cite[Proposition~3.1]{pointless}.
\end{proof}

\begin{table}[ht]
\caption{Lower bounds for discriminants of even rootless positive definite lattices from \cite{pointless}.}
\label{table:packing-old}
\begin{tabular}{c|cccccccccccc}
$k$ & 1 & 2 & 3 & 4 & 5 & 6 & 7 & 8 & 9 & 10 & 11 & 12 \\
\hline
$\delta_{k,0}$ & 4 & 12 & 32 & 64 & 128 & 192 & 256 & 256 & 512 & 370 & 400 & 412
\end{tabular}

\begin{tabular}{c|cccccccccccc}
$k$ & 13 & 14 & 15 & 16 & 17 & 18 & 19 & 20 & 21 & 22 & 23\\
\hline
$\delta_{k,0}$ & 406 & 370 & 318 & 256 & 194 & 135 & 86 & 50 & 26 & 12 & 4
\end{tabular}
\end{table}

\begin{proof}[Proof of Theorem~\ref{thm:rootless lattice discriminant}]
Put $d = \#A_K$.
We first apply Lemma~\ref{L:initial bound}; 
with notation as in Table~\ref{table:packing-new} and Table~\ref{table:packing-old},
we may now assume that $\delta_{k,0} \leq d < \delta_{k'}$ and $d \neq \delta_k$.

We handle all cases with $k \leq 7$ by applying Remark~\ref{rem:strongly perfect}
to handle part (a) of the theorem, then performing direct genus enumeration in the Julia script \texttt{enumerate\_rootless.jl}
to handle (b). In some cases this uses precomputed results from the DefLatDB database \cite{deflatdb};
in any case the results are verified using the methodology described in Remark~\ref{rem:transparent}.

We now appeal to a table of certificates for Lemma~\ref{lem:niemeier criterion3} provided in the GitHub repository. The SageMath script \texttt{verify\_certificates.sage} verifies that all of these certificates are valid (interpreted in the sense of Remark~\ref{rem:rootless certificate} as needed).
Using the SageMath script \texttt{classify\_genera.sage}, we further check that these certificates cover all genera except five genera with $k=8$, for which no valid certificate seems to exist (see Remark~\ref{rem:witnesses2}) but direct enumeration is implemented again in \texttt{enumerate\_rootless.jl}.
\end{proof}

\begin{remark}
The certificates for Lemma~\ref{lem:niemeier criterion3} used in the proof of Theorem~\ref{thm:rootless lattice discriminant} are located in the \texttt{data} directory of the GitHub repository. When possible, they are chosen to use the stricter criteria described in Remark~\ref{rem:niemeier criterion}. In most cases with $k \geq 16$, $T$ is assumed to be the Gram matrix of the appropriate root lattice
\[
A_1, A_2, A_3, D_4, D_5, E_6, E_7, E_8
\]
with respect to the basis corresponding to the following labeling of the $E_8$ Dynkin diagram (retaining the smallest numbered vertices if $\rank(K') < 8$):
\[
    \begin{tikzpicture}
        
        \node[circle,draw,label={[yshift=-.8cm]5}] at (0,0) (t5) {};    
        \node[circle,draw,label={[yshift=-.8cm]1}] at (1,0) (t1) {};    
        \node[circle,draw,label={[yshift=-.8cm]2}] at (2,0) (t2) {};
        \node[circle,draw,label={[xshift=0.4cm,yshift=-0.4cm]3}] at (2,1) (t3) {};
        \node[circle,draw,label={[yshift=-.8cm]4}] at (3,0) (t4) {};
        \node[circle,draw,label={[yshift=-.8cm]6}] at (4,0) (t6) {};
        \node[circle,draw,label={[yshift=-.8cm]7}] at (5,0) (t7) {};
        \node[circle,draw,label={[yshift=-.8cm]8}] at (6,0) (t8) {};        
        
        \draw [-] (t5) edge (t1) (t1) edge (t2) (t2) edge (t3) (t2) edge (t4) (t4) edge (t6) (t6) edge (t7) (t7) edge (t8); 
        
    \end{tikzpicture}
\]
\end{remark}

\begin{remark} \label{rem:witnesses}
While it is not logically necessary to specify how the list of witnesses used in 
 Theorem~\ref{thm:rootless lattice discriminant} was computed
(see Remark~\ref{rem:transparent}),
we consider it morally imperative to provide some insight into how AI was used.
Our approach to finding witnesses was to query AI for SageMath scripts to generate witnesses for particular genera, then run these scripts in ``nearby'' genera to cover as much of the search space as possible. The resulting scripts employed a variety of search techniques which we did not analyze fully.
\end{remark}

\begin{remark} \label{rem:witnesses2}
It should be possible to prove using LP duality that Lemma~\ref{lem:niemeier criterion3} \emph{cannot} be applied to any of the remaining cases. As this is not logically necessary for our purposes, we have not implemented this.

A related point (that we also did not check carefully) is that for $k \leq 7$,
there seem to be many cases 
for which no suitable certificate exists.
Fortunately, this is well within the range where direct genus enumeration is feasible even at the scale required here.
\end{remark}

\section{AI methodology}

\begin{remark} \label{rem:transparent}
We have written this paper according to the principle that while proof construction may use opaque steps, including heavy deterministic computation and potentially irreproducible AI calls, proof \emph{verification} must be restricted to deterministic methods and should be kept as transparent as possible. This principle manifests concretely as follows.
\begin{itemize}
\item
All text in this manuscript and all executable code in the associated GitHub repository
\begin{center}
\url{https://github.com/kedlaya/even-rootless}
\end{center}
was written by the author keystroke-by-keystroke, with no intrusion of LLM-generated artifacts.

\item
The formulation of Lemma~\ref{lem:niemeier criterion3} was developed through AI interactions, but the statement and proof were written independently by the author.

\item
The repository includes some CSV files containing numerical certificates used in the proof of  Theorem~\ref{thm:rootless lattice discriminant}.
These were generated through an AI-enabled process described in Remark~\ref{rem:witnesses};
however, the results were verified by SageMath scripts written by the author.

\item
Any assertion stating the complete list of isomorphism classes of even definite lattices of a given genus can be verified efficiently by checking that each representative matrix represents a lattice of the correct genus (and in particular even and definite);
testing for pairwise nonisomorphism (after optionally hashing by non-genus-invariant data such as the automorphism group or the root lattice); computing the order of the automorphism group of each representative (or even an upper bound on same); and verifying agreement with the Smith--Minkowski--Siegel mass formula (which confirms that no terms are missing).
All genus enumerations performed in Julia (using the Hecke package), or precomputed in DefLatDB, have been verified in this manner.

\end{itemize}
\end{remark}

\subsection*{Acknowledgments}
Thanks to Stevell Muller for help with the DefLatDB database.

\end{document}